\documentclass[11pt,a4paper]{article}
\usepackage[a4paper,textwidth=157mm,textheight=241mm,headheight=14pt,
            headsep=8mm,footskip=12mm,top=29mm]{geometry}
\usepackage{amsmath,amsthm,amssymb,mathtools,microtype}
\usepackage{enumitem,fancyhdr,cite}
\usepackage[hidelinks,bookmarksnumbered]{hyperref}
\hypersetup{pdftitle={Infinite deletions from asymptotic bases},
  pdfauthor={Xiao-Hui Yan},pdfkeywords={Additive basis, minimal asymptotic basis, sumset}}
\setlist[enumerate]{label=\textup{(\roman*)},leftmargin=2.15em,
                    itemsep=2pt,topsep=4pt,parsep=0pt}
\numberwithin{equation}{section}
\newtheorem{theorem}{Theorem}[section]
\newtheorem{lemma}[theorem]{Lemma}
\newtheorem*{problem}{Problem}
\theoremstyle{remark}
\newtheorem*{remark}{Remark}
\newcommand{\N}{\mathbb N}
\newcommand{\Z}{\mathbb Z}
\newcommand{\sm}{\setminus}
\newcommand{\sig}[1]{\Sigma_{\le #1}}
\newcommand{\stepname}[1]{\par\medskip\noindent\textit{#1.}\enspace}
\begin{document}
\thispagestyle{plain}
\begin{center}
{\LARGE\bfseries Infinite deletions from asymptotic bases\par}
\vspace{13pt}
{\large Xiao-Hui Yan\par}
\vspace{6pt}
{\small\itshape School of Mathematics and Statistics, Anhui Normal University,\\
Wuhu 241002, PR China\par}
\vspace{3pt}
{\small\href{mailto:yanxiaohui_1992@163.com}{\texttt{yanxiaohui\_1992@163.com}}\par}
\end{center}

\begin{abstract}
We give a negative answer to Erd\H{o}s Problem~881 for every
integer $k\ge3$. For each such $k$ we construct an asymptotic
basis $A$ of least order $k$ such that no infinite subset of $A$
can be removed while leaving an asymptotic basis of order $k+1$.
In fact, every positive integer is a sum of at most $k$ elements
of $A$, and every infinite subset of $A$ contains a three-element
set $D$ such that infinitely many positive integers cannot be
written as sums of at most $k+1$ elements of $A\sm D$.
Together with Lee's result for $k=2$, this shows that $3$ is the
least order for which the answer is negative.
\end{abstract}

\normalsize

\section{Introduction}

Let $\N$ be the set of all positive integers. For any set $A\subseteq\N$
and any positive integer $h$, let
\[
 hA=\{a_1+a_2+\cdots+a_h:a_i\in A\ (1\le i\le h)\},\qquad
 \sig{h}(A)=\bigcup_{i=1}^h iA.
\]
The summands need not be distinct. We call $A$ an \emph{asymptotic
basis of order $h$} if $\sig{h}(A)$ contains all sufficiently large
integers. The least such $h$ is the \emph{least asymptotic order}
of $A$. When exactly $h$ summands are required, we state the
condition in terms of $hA$. All intervals are intervals of integers.
We write $m\cdot A=\{ma:a\in A\}$.

In 1955, St\"ohr \cite{St} introduced the notion of a minimal
asymptotic basis. An asymptotic basis $A$ of order $h$ is said to
be minimal if no proper subset of $A$ is an asymptotic basis of
order $h$. For sums of exactly $h$ terms, H\"artter \cite{Ha} proved
the existence of minimal asymptotic bases, and Nathanson \cite{Na}
gave explicit examples. Jia and Nathanson \cite{JN} gave a simple
construction for every $h\ge2$. Nathanson \cite{Na88} also constructed
bases by partitioning the exponents in the binary expansions of
integers. For results on the minimality of such bases, see Chen and
Chen \cite{CC}, Chen and Tang \cite{CT} and Chen, S\'andor and
Yang \cite{CSY}.

What happens if only the removal of an infinite subset is required
to destroy the basis property? In 1975, Erd\H{o}s and Nathanson
\cite[Theorems 1 and 2]{EN75} proved that for every positive integer
$r$ there exists a set $A$ such that, for every $F\subseteq A$,
\[
  2(A\sm F)\ \text{contains all sufficiently large integers}
       \quad\Longleftrightarrow\quad |F|<r.
\]
They also constructed a set $A$ for which the same equivalence holds
with $|F|<r$ replaced by $|F|<\infty$. In 1979, they showed that
such a set can be chosen to consist of square-free integers
\cite[Theorem 1]{EN79}. For every $h\ge2$, Erd\H{o}s, Nathanson and
Tetali \cite[Theorem 3]{ENT} proved that the basis of Erd\H{o}s and
Tetali \cite{ET} contains a subset $A$ such that, for every
$F\subseteq A$, the set $h(A\sm F)$ contains all sufficiently large
integers if and only if $F$ is finite.

In 1998, Erd\H{o}s \cite{Er} asked whether one additional summand
suffices after the removal of a suitably chosen infinite subset.
His question is recorded as Problem~881 in \cite{EP}.

\begin{problem}
Let $A$ be an asymptotic basis of order $k$. Suppose that for every
infinite subset $B$ of $A$, the set $A\sm B$ fails to be an asymptotic
basis of order $k$. Does there exist an infinite subset $B$ of $A$
such that $A\sm B$ is an asymptotic basis of order $k+1$?
\end{problem}

The hypothesis in this problem is weaker than minimality in the
usual sense. In particular, it allows $A$ to remain a basis of
order $k$ after the removal of any finite subset.

For $k=1$ the answer is affirmative. Indeed, if $[a,\infty)\subseteq A$,
put $B=\{a+2,a+4,\ldots\}$. For $n\ge2a+2$, at least one of $n-a$
and $n-a-1$ belongs to $A\sm B$. Since $a,a+1\in A\sm B$, we
have $n\in2(A\sm B)$.

In May 2026, Svyable \cite{Sv} posted a manuscript claiming a
negative answer for every $k\ge2$. Gaps in the proof were reported
in the subsequent discussion of Problem~881.

For $k=2$ the answer is in fact affirmative. Lee \cite{Lee} proved
in Lean that if $2A$ contains all sufficiently large integers, then
$3(A\sm B)$ contains all sufficiently large integers for some
infinite $B\subseteq A$. No minimality assumption is needed.
Lemma~\ref{trans} below gives the corresponding assertion for sums
of at most two and at most three terms. Lee's result also answers
a question of Erd\H{o}s and Nathanson \cite[p.~155]{EN80}. Under
the convention of exactly $h$ summands, a basis of order two
cannot be a minimal asymptotic basis of order three.

Recently, Guillabert and Camelo \cite{GC} gave a negative answer for
$k=17$. They constructed a set $G$ of nonnegative integers containing
$0$ and $1$ such that $17G$ contains all sufficiently large integers
and, for each $a\in G\sm\{0\}$, there is a positive integer
$n_a\notin18(G\sm\{a\})$, where the $n_a$ are pairwise distinct.
Put $C=G\sm\{0\}$. Then $\sig{17}(C)$ contains all sufficiently
large integers and, for every infinite $F\subseteq C$, we have
\[
             \{n_a:a\in F\}\subseteq\N\sm\sig{18}(C\sm F).
\]

A dilation of this example gives counterexamples of higher order.
For $k>17$ put $m=k-16$ and $T=\{1\}\cup(m\cdot C)$. Writing
$n=mq+r$ with $0\le r<m$, we see that every sufficiently large $n$
is a sum of at most $17+r\le k$ elements of $T$. For an infinite
$B\subseteq T$ put $F=\{c\in C:mc\in B\}\sm\{1\}$. Then $F$ is
infinite, $1\in C\sm F$ and
\[
       mn_a+m-1\notin\sig{k+1}(T\sm B)\qquad(a\in F).
\]
Indeed, any such representation would contain $m-1+\ell m$ ones
for some $\ell\ge0$. Remove $m-1$ ones and group the remaining
ones into blocks of $m$. Dividing by $m$ gives a representation
of $n_a$ by at most $k+1-(m-1)=18$ elements of $C\sm F$,
a contradiction.

In this paper we give a negative answer to Erd\H{o}s Problem~881
for every $k\ge3$. In the argument above, infinitely many distinct
values of $a$ give rise to infinitely many omitted integers $n_a$.
In our construction, given any infinite subset of the basis, we can
choose three elements from it so that the removal of these three
elements alone prevents infinitely many integers from being
represented by at most $k+1$ summands.

\begin{theorem}\label{main}
For every integer $k\ge3$ there exists a set $A_k\subseteq\N$ such that
\begin{equation}\label{least}
 \Sigma_{\le k}(A_k)=\N,\qquad
 \bigl|\N\sm\Sigma_{\le k-1}(A_k)\bigr|=\infty.
\end{equation}
For every infinite $B\subseteq A_k$ there is a set $D\subseteq B$
with $|D|=3$ such that
\begin{equation}\label{omit}
       \bigl|\N\sm\Sigma_{\le k+1}(A_k\sm D)\bigr|=\infty .
\end{equation}
\end{theorem}

By \eqref{least}, $A_k$ has least asymptotic order $k$. For any
infinite $B\subseteq A_k$, choose $D\subseteq B$ as in \eqref{omit}.
Since $A_k\sm B\subseteq A_k\sm D$, it follows from \eqref{omit}
that $A_k\sm B$ fails to be an asymptotic basis of either order
$k$ or order $k+1$. Thus $A_k$ is a counterexample to
Problem~881. Together with the cases $k=1,2$ discussed above,
this proves that the answer is affirmative if and only if $k\le2$.

We use the congruence argument of Guillabert and Camelo
\cite[Sections 2 and 6]{GC} and their two ways of representing the
exceptional integers. The main difficulty occurs for $k=3$.
In their construction, a sum of five nonzero elements determines
the summands up to permutation. Any set $A\subseteq\N$ with this
uniqueness property satisfies
\[
                 \binom{A(x)+4}{5}\le 5x,\qquad
                 A(x)=|A\cap[1,x]|.
\]
Thus $A(x)=O(x^{1/5})$, whereas an asymptotic basis of order
three must satisfy
\[
                 x-O(1)\le A(x)+A(x)^2+A(x)^3.
\]

We construct a set $S$ in which each element occurs in only
finitely many nontrivial solutions of $a+b=c+d$. For $a\in S$,
let $N_S(a)$ consist of $a$ and all elements occurring with $a$
in such a solution. From any infinite subset of $S$ we can then
choose three elements for which the sets $N_S(a)$ are pairwise
disjoint (Lemma~\ref{separate}). Denote this triple by $D$.

Suppose that $n\notin4(S\sm D)$. For each $x\in S\sm D$, every
representation of $n-x$ by three elements of $S$ must use an
element of $D$. We are free to choose this element separately
for each $x$. In Claim~2 of Section~\ref{technical} we show how
the disjointness of the sets $N_S(a)$ ensures that at least one
of the three choices is available.

In Section~\ref{construction} we
construct $S$ for sums of exactly three terms, assuming an extension
lemma proved in Section~\ref{technical}. A translation then gives
$A_3$, and a dilation followed by adjoining $1$ gives $A_k$ for
$k\ge4$ (see Section~\ref{final}).

\section{Preliminary lemmas}\label{pre}

We first give a simple relation between the two conventions for
asymptotic bases.

\begin{lemma}\label{trans}
Let $A\subseteq\N$ and put $S_A=\{1\}\cup\{a+1:a\in A\}$. If
$D\subseteq A$, write $D+1=\{d+1:d\in D\}$. For $n,j\in\N$,
\begin{equation}\label{translation}
 n\in\Sigma_{\le j}(A\sm D)
 \quad\Longleftrightarrow\quad
 n+j\in j\bigl(S_A\sm(D+1)\bigr).
\end{equation}
\end{lemma}

\begin{proof}
If $n=a_1+\cdots+a_i$, where $1\le i\le j$ and $a_1,\ldots,a_i\in A\sm D$,
then
\[
 n+j=(a_1+1)+\cdots+(a_i+1)+\underbrace{1+\cdots+1}_{j-i}.
\]
Conversely, in a representation of $n+j$ by $j$ elements of
$S_A\sm(D+1)$, omit the terms equal to $1$ and subtract $1$ from
each of the remaining terms. There is at least one such term since
$n>0$. This proves Lemma~\ref{trans}.
\end{proof}

In particular, if $A$ is a basis of order two, then $2S_A$ contains
all sufficiently large integers. By \cite{Lee}, we can delete infinitely
many elements from $S_A$ so that the sums of three remaining elements
still represent all sufficiently large integers. We may retain $1$,
since this changes the deletion by at most one element. The deleted
set is then of the form $D+1$ with $D$ infinite. By \eqref{translation},
$A\sm D$ is a basis of order three.

\begin{samepage}
Let $S\subseteq\N$. A solution of
\begin{equation}\label{equality}
             x_1+x_2=x_3+x_4,\qquad x_1,x_2,x_3,x_4\in S,
\end{equation}
is said to be nontrivial if $(x_1,x_2)$ is not a permutation of
$(x_3,x_4)$. In such a solution the two sides have no common term.
\par\end{samepage}

For $a\in S$, let $N_S(a)$ consist of $a$ and all elements of $S$
occurring together with $a$ in a nontrivial solution of
\eqref{equality}. Clearly, $x\in N_S(a)$ if and only if $a\in N_S(x)$.
We say that a three-element set $D\subseteq S$ is \emph{separated
in $S$} if
\begin{equation}\label{separation}
       N_S(a)\cap N_S(a')=\varnothing\qquad(a,a'\in D,\ a\ne a').
\end{equation}

\begin{lemma}\label{separate}
If $N_S(a)$ is finite for each $a\in S$, then every infinite
subset of $S$ contains a separated three-element set.
Regardless of this finiteness assumption, every separated
three-element set $D$ in $S$ has the following properties.
\begin{enumerate}
\item For each $x\in S$, there is at most one $a\in D$ such that
$a+x$ has more than one representation as a sum of two elements
of $S$, apart from the order of the summands.
\item For each integer $t$, there are at most two $a\in D$ such that
$t-a\in S$.
\end{enumerate}
\end{lemma}

\begin{proof}
After choosing $a$ in the given infinite subset of $S$, discard the elements of
\[
                     \bigcup_{x\in N_S(a)}N_S(x).
\]
This union is finite. By the symmetry of the relation $x\in N_S(a)$,
each remaining element $b$ satisfies $N_S(b)\cap N_S(a)=\varnothing$.
Repeating the argument gives the desired three-element set.

If $a+x$ has two distinct unordered representations, then $x\in N_S(a)$.
Thus (i) follows from \eqref{separation}. To prove (ii), suppose that
$t=a_i+x_i$ with $x_i\in S$ for three distinct elements $a_1,a_2,a_3$
of $D$. At least two of the three unordered pairs are different.
Equating their sums gives a nontrivial solution of \eqref{equality}
involving two distinct elements of $D$, contrary to \eqref{separation}.
\end{proof}

In the next lemma we choose a subset of a given set of multiples of
$m$ so as to avoid certain values, differences and sums. The bounds on
the summands in \eqref{balanced} will be used when we restrict the
chosen set to a finite interval.

\begin{lemma}\label{select}
Let $m,U,K$ be positive integers with $U>1000m$. Let $V$ be a set of
multiples of $m$ greater than $1.1U$ which contains all multiples of
$m$ greater than $2U$. Suppose that each multiple $L\ge3.9U$ of $m$
has at least $L/(100m)$ representations
\begin{equation}\label{balanced}
       L=x+y,\qquad x,y\in V,\qquad 0.4L\le x<y\le0.6L .
\end{equation}
Let $M$ be sufficiently large in terms of $m,U$ and $K$. Consider
any family of at most $K$ equations of the forms
\begin{equation}\label{forbidden}
             x=c,\qquad x-y=c,\qquad x+y=c,
             \qquad c\in\Z,\quad |c|\ge M.
\end{equation}
Let $\mathcal H$ consist of the integers $c$ for which $x+y=c$
occurs in the family. Then there exists a set $Y\subseteq V$ with
the following properties.
\begin{enumerate}
\item $V\cap[1,\sqrt M]\subseteq Y$.
\item None of the given equations has a solution in $Y$, even if
$x=y$ is allowed.
\item Each multiple $L\ge3.9U$ of $m$ with $L\notin\mathcal H$ has
a representation \eqref{balanced} with $x,y\in Y$.
\end{enumerate}
If no equation of the second type is given, $Y$ can be chosen to
contain all sufficiently large multiples of $m$.
\end{lemma}

\begin{proof}
For each equation $x=c$ delete $c$ from $V$ if it is present.
For each equation $x+y=c$ delete $c/2$ if it belongs to $V$.
On the remaining set form a graph by joining distinct vertices
if, in some order, they satisfy one of the given equations.
Its maximum degree is at most $3K$.

Put $F=V\cap[1,\sqrt M]$. Since $2\sqrt M<M$, no element of $F$
has been deleted and no two elements of $F$ are adjacent. We retain
all elements of $F$ and delete all their neighbors. At most $3K\sqrt M$
vertices are deleted in this way, and each of them is at least
$M-\sqrt M$.

Let $L\ge3.9U$ be a multiple of $m$ with $L\notin\mathcal H$.
If $L\le\sqrt M$, both summands in every representation
\eqref{balanced} belong to $F$.
Suppose that $L>\sqrt M$. The pairs in \eqref{balanced} are pairwise
disjoint. The first deletion eliminates at most $K$ pairs.
Since $L\notin\mathcal H$, two vertices of a remaining pair can
be adjacent only because of an equation $x-y=c$. Each such
equation accounts for at most one unordered pair of sum $L$.
Thus the number of pairs left with nonadjacent members is at least
\[
 \frac{L}{100m}-2K-
 \begin{cases}
 0,& L<M-\sqrt M,\\
 3K\sqrt M,& L\ge M-\sqrt M .
 \end{cases}
\]
This is at least $L/(200m)$ if $M$ is sufficiently large.

For each such pair take the union of the closed neighborhoods of
its two members in the remaining graph. We can choose at least
$L/(400m(1+9K^2))$ pairs for which these unions are pairwise disjoint.
Indeed, after a pair has been chosen, it suffices to discard all pairs
having a member at distance at most two from either of its members.
Since each ball of radius two contains at most
$1+3K+3K(3K-1)=1+9K^2$ vertices and the pairs are disjoint, we
discard at most $2(1+9K^2)$ pairs, including the chosen pair.
We make this choice of pairs separately for each $L$, leaving
the graph unchanged.

We now make a single random choice for all $L$. Select each remaining
vertex outside $F$ independently with probability $p=1/(10K+10)$.
Let $Y$ consist of $F$ together with
all selected vertices having no selected neighbor. Then (i) and (ii) hold.
For each of the chosen pairs the probability that both members
belong to $Y$ is at least $p^2(1-p)^{6K}$, since together they
have at most $6K$ neighbors. This bound also holds if one or both
members belong to $F$. For a fixed $L$ these events are independent,
as they depend on choices in disjoint sets of vertices. Hence, with
$c_K=p^2(1-p)^{6K}/(400(1+9K^2))$, the probability that (iii) fails
for some $L$ is at most
\[
              \sum_{L>\sqrt M}\exp(-c_K L/m)<1
\]
for sufficiently large $M$. Thus such a set $Y$ exists. If there is
no equation of the second type, all sufficiently large vertices are
isolated and may be included in $Y$. This completes the proof.
\end{proof}

\begin{remark}
In one application of Lemma~\ref{select}, $V$ consists of all
multiples of $m$ greater than $1.1U$ except for those in at most
$s$ residue classes modulo $Q$ up to $2U$. Suppose that $(m,Q)=1$,
$Q>1000(s+1)$ and $U>10^4mQ$. To verify \eqref{balanced}, let
$L\ge3.9U$ be a multiple of $m$. Choose a multiple $x$ of $m$ in
$[0.4L,0.5L)$ and put $y=L-x$. There are at least $0.1L/m-1$
choices for $x$ before the deletion. By the Chinese remainder
theorem, each excluded class rules out at most $0.1L/(mQ)+1$
choices for each of $x$ and $y$. Thus there remain at least
\[
       \frac{0.1L}{m}-1-2s\left(\frac{0.1L}{mQ}+1\right)
       \ge\frac{L}{100m}
\]
choices, since $L\ge3.9U$. Also $x,y\ge1.56U$. If no class is
deleted, $U>1000m$ alone suffices.
\end{remark}

\section{The construction for three summands}\label{construction}

The main step is to construct a set $S$ for which $3S=[3,\infty)$
and $4(S\sm D)$ omits infinitely many integers for each separated
three-element subset $D$ of $S$. At each stage we use an auxiliary
basis which, from some point on, consists of all multiples of an
integer $Q$. We retain a finite initial segment and extend it at
the next stage. Once a segment has been fixed, the nontrivial
solutions of \eqref{equality} involving any of its elements remain
unchanged.

Let $A_0\subseteq\N$, let $Q$ be a positive integer and let $H$ be
a finite subset of $A_0$. We call $(A_0,Q,H)$ \emph{admissible} if
the following conditions hold.
\begin{enumerate}
\item For all sufficiently large $x$, $x\in A_0$ if and only if
$Q\mid x$. The set $A_0$ meets every residue class modulo $Q$ and
$3A_0=[3,\infty)$.
\item $Q>1000(|H|+1)$. Each $h\in H$ has nonzero residue modulo $Q$
and is the only member of $A_0$ in its class. Only finitely many
nontrivial solutions of \eqref{equality} in $A_0$ involve an element
of $H$.
\end{enumerate}
The elements of $H$ are those already fixed. Given a separated
triple in $H$, the next lemma produces a large integer which cannot
be represented by four terms after the removal of this triple.
We defer the proof to Section~\ref{technical}.

\begin{lemma}\label{step}
Suppose that $(A_0,Q,H)$ is admissible and $R\in\N$. There exist
an admissible triple $(A',q,P)$ and an integer $X>R$ such that
\[
        H\subseteq P=A_0\cap[1,X]=A'\cap[1,X].
\]
Moreover, the nontrivial solutions of \eqref{equality} involving
an element of $H$ are the same in $A_0$ and $A'$. If a three-element
set $D\subseteq H$ separated in $A_0$ is given, we may choose $A'$
so that
\begin{equation}\label{goal}
                n\notin4(A'\sm D)\qquad\text{for some } n>X .
\end{equation}
\end{lemma}

To obtain infinitely many omissions for the same triple, we apply
Lemma~\ref{step} repeatedly. At each stage we fix a long enough
initial segment to preserve all earlier omissions.

\begin{lemma}\label{base}
There exists a set $S\subseteq\N$ with $1,2\in S$ such that
\[
             3S=[3,\infty),\qquad |\N\sm2S|=\infty .
\]
For any infinite subset $B$ of $S$, there exists $D\subseteq B$
with $|D|=3$ such that $|\N\sm4(S\sm D)|=\infty$.
\end{lemma}

\begin{proof}
Let $Q_0>10^5$ be an integer and put
\[
     S_0=[1,Q_0]\cup(Q_0\cdot\N),\qquad H_0=\varnothing,\qquad X_0=0.
\]
Then $(S_0,Q_0,H_0)$ is admissible. Indeed, for $3\le g\le Q_0+2$
we have $g=1+1+(g-2)$, and for $g>Q_0+2$ we can write
$g=1+r+tQ_0$ with $1\le r\le Q_0$ and $t\ge1$.

Following Erd\H{o}s and Nathanson \cite[proof of Theorem 1]{EN75},
we enumerate the three-element subsets of $\N$ in a sequence
$D_1,D_2,\ldots$ in which every such subset occurs infinitely often. Suppose that
$(S_{s-1},Q_{s-1},H_{s-1})$ and $X_{s-1}$ have been chosen. Take
$R$ larger than $s$, $X_{s-1}$ and all the integers $n_i$ chosen at
earlier stages. Apply Lemma~\ref{step} to $(S_{s-1},Q_{s-1},H_{s-1})$.
If $D_s\subseteq H_{s-1}$ and $D_s$ is separated in $S_{s-1}$,
prescribe $D_s$ in that lemma. Otherwise apply the lemma without
prescribing a triple. Denote the resulting triple and integer by
$(S_s,Q_s,H_s)$ and $X_s$, respectively. In the former case choose
$n_s>X_s$ such that
\[
                         n_s\notin4(S_s\sm D_s).
\]

By Lemma~\ref{step},
\[
 H_{s-1}\subseteq H_s=S_{s-1}\cap[1,X_s]=S_s\cap[1,X_s].
\]
Put $S=\bigcup_{s\ge1}H_s$. Since the $X_s$ increase strictly, we
have $S\cap[1,X_s]=H_s$ for every $s\ge1$. In particular,
$1,2\in S$. For $g\ge3$ take $s$ with $X_s\ge g$. All three terms
in any representation of $g$ in $3S_s$ belong to $H_s$. Hence
$3S=[3,\infty)$.

For $a\in H_s$, all nontrivial solutions of \eqref{equality} in
$S_s$ involving $a$ are preserved at every later stage. Each such
solution therefore belongs to $S$ once $X_t$ exceeds all four of its
entries. Conversely, any solution in $S$ occurs in $S_t$ for all
sufficiently large $t$. It follows that
\[
          N_S(a)=N_{S_t}(a)=N_{S_s}(a)\qquad(t\ge s,\ a\in H_s).
\]
In particular, $N_S(a)$ is finite for every $a\in S$.

Let $B\subseteq S$ be infinite. By Lemma~\ref{separate}, there is a
three-element set $D\subseteq B$ separated in $S$. For every
sufficiently large $s$ with $D_s=D$, we have $D\subseteq H_{s-1}$
and $D$ is separated in $S_{s-1}$. Thus $n_s$ is chosen at each
of these stages. Since $X_{s+1}>n_s$, we have
\[
              S\cap[1,n_s]=S_s\cap[1,n_s].
\]
All summands are positive, so $n_s\notin4(S\sm D)$. The integers
$n_s$ so obtained are strictly increasing. This proves that
$\N\sm4(S\sm D)$ is infinite.

It remains to prove that $\N\sm2S$ is infinite. We use a subtraction
argument related to that of Erd\H{o}s and Nathanson \cite[Theorem 1]{EN80}.
First observe that every nonzero integer has only finitely many
representations as a difference of two elements of $S$. Indeed,
fix one representation $d=x-y\ne0$. Any other representation
$d=x'-y'$ gives a nontrivial solution $x+y'=x'+y$ of
\eqref{equality}. In particular, $x',y'\in N_S(x)$, which is finite.

Suppose, to the contrary, that $2S$ contains all sufficiently large
integers. Fix $D$ as above and take four distinct integers
$t_1,t_2,t_3,t_4$ in $2(S\sm D)$. For every sufficiently large
$n\notin4(S\sm D)$ we have $n-t_i\in2S$ for each $i$. If
$n-t_i$ belonged to $2(S\sm D)$, adding back $t_i$ would give
$n\in4(S\sm D)$. Thus
\[
                     n-t_i\in 2S\sm 2(S\sm D).
\]
Write $n-t_i=d_i+x_i$ with $d_i\in D$ and $x_i\in S$. As $|D|=3$,
there exist $i<j$ with $d_i=d_j$. For infinitely many $n$ we can
take the same $i,j$ and the same common value of $d_i,d_j$. Since
$x_i=n-t_i-d_i$, this gives infinitely many distinct representations
of $t_j-t_i=x_i-x_j\ne0$, a contradiction.
\end{proof}

\section{Proof of Lemma~\ref{step}}\label{technical}

We first explain the two exceptional cases in the proof. Suppose
that $D$ is given and put $b=\min D$. For the moment assume that we
have chosen a finite set $O$ containing $D$ and meeting every residue
class modulo an integer $q>b$, and that $b$ is the only element of
$O$ in its class. Put $O'=O\sm D$. We wish to adjoin multiples of
$q$ to $O$ in such a way that the enlarged set $A'$ satisfies
$3A'=[3,\infty)$ and $n\notin4(A'\sm D)$ for some large
$n\equiv b\pmod q$.

Suppose that $n>4\max O$. In a representation of $n$ by four
elements of $A'\sm D$, at least one summand must be new. Four new
summands would give $n\equiv0\pmod q$, and three would force the
fourth to be $b\in D$. Thus, writing $Z^*$ for the set of new elements,
we need only ensure that
\[
            Z^*\cap(n-3O')=\varnothing,\qquad
           2Z^*\cap(n-2O')=\varnothing,
\]
where $n-F=\{n-f:f\in F\}$.

For each $j$ modulo $q$ fix $e_j\in O$ with $e_j\equiv j\pmod q$.
For large $g\equiv j\pmod q$ we would like to write $g=e_j+z_1+z_2$
with $z_1,z_2\in Z^*$. The second restriction prevents us from doing
this when
\begin{equation}\label{exception}
  g=n+e_j-c_1-c_2,\qquad c_1,c_2\in O',\quad
                          c_1+c_2\equiv b\pmod q.
\end{equation}
If $x=c_1+c_2-e_j\in O'$, then $g=n-x$. Every representation of
$g$ by three elements of $A'$ must use an element of $D$, since
otherwise we could adjoin $x$ to obtain a representation of $n$
in $4(A'\sm D)$. In this case we shall take $a(x)\in D$, $y(x)\in O$
and adjoin $n-a(x)-x-y(x)$. If $c_1+c_2-e_j\notin O'$, we shall take
$u_j,v_j\in O$ and adjoin $g-u_j-v_j$. In either case the new element
is of the form $n-t$. To preserve the omission of $n$ it suffices to
have $t\notin3O'$ and $t<\min Z^*$.

These are the two types of exceptional representations used by
Guillabert and Camelo \cite[Sections 5 and 6]{GC}. Here we choose
$a(x)$ separately for each $x$ and the pair $u_j,v_j$ for each
residue~$j$.

In Steps~1 and~2 we pass from $Q$ to $q$ while
preserving the prescribed initial segment. If $D$ is given,
we construct $O$ in Steps~3 and~4 so that both exceptional cases
can be handled. Only then do we choose $n$ and complete the
construction of $A'$ in Steps~5 and~6.

For an integer $w$, let $w\bmod q$ denote its least nonnegative
residue modulo $q$. For a set $F$ put $F\bmod q=\{w\bmod q:w\in F\}$.

\stepname{1. Choice of the new modulus}
Fix a representative in $A_0$ of each residue class modulo $Q$.
Choose an integer $X>\max\{R,10^4Q\}$ so large that
$P=A_0\cap[1,X]$ contains $H$ and all entries of all nontrivial
solutions of \eqref{equality} in $A_0$ involving an element of $H$.
We also require that the chosen representatives be less than $X/100$
and that, for $x\ge X/100$, we have $x\in A_0$ if and only if $Q\mid x$.
Choose a prime $q>10^6 Q(X+1)$. Since $X<q$, we may regard $P$ as
a set of residues modulo $q$.

For $j\in P$ put $e_j=j$. For each $j\notin P$, $0\le j<q$, choose
a positive integer $e_j\equiv j\pmod q$ such that
\[
       e_j\bmod Q\notin (H\cup(-H)\cup\{0\})\bmod Q.
\]
Distribute these $e_j$ among the allowed classes modulo $Q$ so
that the numbers of representatives in any two classes differ by
at most one. Since $(Q,q)=1$, the Chinese remainder theorem allows
us to choose the first of these representatives arbitrarily large
and greater than $10X$, and each subsequent one greater than ten
times the preceding one.

Put
\[
 T=\{t\in\N:t>X,\ Q\mid t,\ t\bmod q\notin P\},\qquad
 F=\{e_j:0\le j<q,\ j\notin P\}.
\]
We take the first representative large enough that
\[
                   3|H|(|P|+q)^2<0.008\min F/Q.
\]
This bound will ensure that enough pairs remain after the
following deletions from $T$. We wish to rule out every
nontrivial solution
\[
                   h+x=y+z,\qquad h\in H,\quad x,y,z\in P\cup F\cup T,
\]
involving an element of $F$. If both sides contain a member of $T$,
the other term on the right is congruent to $h$ modulo $Q$ and
hence equals $h$. If $y,z\in T$ and $x\in F$, then
$x\equiv-h\pmod Q$, again impossible. Thus at most one term belongs
to $T$. If there is none, the largest element of $F$ occurring in
the equality exceeds the sum of the two terms on the opposite side.

If there is just one term from $T$, it is determined by the other
three. Let $T_0$ be the set of all such values. By choosing the
position of this term and the two entries other than $h$ we see that
\[
        |T_0|\le 3|H|(|P|+q)^2,\qquad
        t\ge 0.8\min F\quad(t\in T_0).
\]
The second inequality follows by considering the largest element
of $F$ in the equality. Put $A_1=P\cup F\cup(T\sm T_0)$. The
nontrivial solutions involving an element of $H$ are now precisely
those in $P$. Also, each $p\in P$ is the only element of $A_1$ in
its residue class modulo $q$.

Let $g>X$ and let $e$ be the representative of $g$ modulo $Q$
chosen in $A_0$ at the outset. Put $L=g-e$. Then $L>0.99X$ and
$Q\mid L$. Since $0.4L>X/100$, there are at least $0.1L/Q-1$ pairs
\[
       x+y=L,\qquad Q\mid x,\quad Q\mid y,\quad
                          0.4L\le x<y\le0.6L
\]
in $A_0$. We show that at least one such pair lies in $A_1$.
All terms at most $X$ belong to $P$. If $L<q/2$, neither term
greater than $X$ can be congruent modulo $q$ to an element of $P$.
If~$L\ge q/2$, the Chinese remainder theorem shows that the number
of pairs lost by excluding the classes of $P$ is at most
\[
  2|P|\left(\frac{0.1L}{Qq}+1\right)
       \le \frac{(0.2+4Q)X}{q}\frac{L}{Q}<10^{-5}\frac{L}{Q}.
\]
If $T_0\cap[1,L]\ne\varnothing$, then $L\ge0.8\min F$, so our
choice of $\min F$ gives $|T_0|<0.01L/Q$. Since the pairs are
disjoint, deleting $T_0$ leaves at least one
pair, as desired. Thus $g=e+x+y\in3A_1$. For $3\le g\le X$ we
already have $g\in3P$, by positivity of the summands.

Choose an integer $U>10^4Qq$ so large that $X$, all the $e_j$ and
all elements of $T_0$ are less than $U/100$. Put $E_0=A_1\cap[1,U]$.
Since $0.6\cdot1.4<1$, these representations give
\begin{equation}\label{Ucover}
                      [3,1.4U]\subseteq3E_0 .
\end{equation}
Every element of $E_0$ above $U/100$ is a multiple of $Q$.
Moreover, $E_0$ contains every multiple $w$ of $Q$ in $[U/10,U/5]$
such that $w\bmod q\notin P$.

\stepname{2. Representations in the interval $[3,4U]$}
We now introduce multiples of $q$. To prevent new nontrivial
solutions involving $H$, we exclude certain classes modulo $Q$
in the interval $(1.1U,2U]$. Put
\[
 V=\{v\in\N:q\mid v,\ v>1.1U,\
          (v>2U\ \text{or}\ v\bmod Q\notin(-H)\bmod Q)\}.
\]
We first prove that
\begin{equation}\label{bridge}
         [3,4U]\subseteq 3\bigl(E_0\cup (V\cap[1,4U])\bigr).
\end{equation}
By \eqref{Ucover} it suffices to consider $1.4U<g\le4U$.
Choose $j\notin P$ with
\[
                 (g-j)\bmod q\notin P,\qquad
                 (g-e_j)\bmod Q\notin (-H)\bmod Q .
\]
Among the $q-|P|$ possible values of $j$, at most $|P|$ fail the
first condition. By our choice of the $e_j$ modulo $Q$, at most
$|H|(1+q/(Q-2|H|-1))$ fail the second. The sum of these bounds is
less than $q-|P|$ since $Q>1000(|H|+1)$ and $q>10^6 Q(X+1)$.
As $U>10^4Qq$, there exists a multiple $w$ of $Q$ in $[U/10,U/5]$
with $w\equiv g-e_j\pmod q$. By the first condition, $w\in E_0$.
Now $g-e_j-w$ is a multiple of $q$
greater than $1.4U-U/100-U/5=1.19U$ and at most $4U$. Its
residue modulo $Q$ equals that of $g-e_j$, so $g-e_j-w\in V$.
This proves \eqref{bridge}.

Next consider a nontrivial solution
\[
      p+x=f+g,\qquad p\in P,\quad x,f,g\in E_0\cup V,
\]
with at least one term in $V$. If both sides contain a term from
$V$, then the other term on the right is congruent to $p$ modulo
$q$ and hence equals $p$, a contradiction. If $x\in E_0$, then
$p+x\le1.01U$, whereas every member of $V$ exceeds $1.1U$.
Consequently $x\in V$ and $f,g\in E_0$. Both $f$ and $g$ exceed
$U/100$, since otherwise $f+g\le1.01U$. Hence $Q\mid f$, $Q\mid g$,
$x\le2U$ and $x\equiv-p\pmod Q$. In particular $p\notin H$ by the
definition of $V$. Thus every such solution lies in $[1,2U]$ and
none involves $p\in H$.

If no triple is prescribed, take $A'=E_0\cup V$. For $g>4U$,
choose $j=g\bmod q$. The multiple $g-e_j>3.9U$ of $q$ is a sum
of two members of $V$ by the estimate following Lemma~\ref{select},
with $m=q$ and $s=|H|$. Together with \eqref{bridge} this gives
$3A'=[3,\infty)$. All representatives $e_j$ are present. Each
$p\in P$ is the only member of $A'$ in its nonzero residue class
modulo $q$, and $q>1000(|P|+1)$.
All nontrivial solutions involving a member of $P$ lie in $[1,2U]$,
and those involving a member of $H$ are unchanged. This proves the
lemma when no triple is prescribed.

\stepname{3. The two exceptional cases}
Suppose now that $D$ is prescribed and put $b=\min D$. We shall
enlarge $E_0$ and choose a subset $Y$ of $V$. The purpose of the
enlargement is to supply $y(x)$ when $c_1+c_2-e_j=x\in O'$
and $u_j,v_j$ when $c_1+c_2-e_j\notin O'$ in \eqref{exception}.

Choose an integer $M$ sufficiently large in terms of $E_0,U,q$,
with $\sqrt M>10U$. For each residue class modulo $q$ outside $P$,
choose two distinct representatives. Choose the first greater than
$100(M+U)$ and each subsequent one greater than ten times the preceding
one. Denote the set of these $2(q-|P|)$ integers by $W$ and put
$E=E_0\cup W$. Each $p\in P$ is still the only element of $E$ in
its class modulo $q$.

We shall use the following observation repeatedly. In a signed sum of
at most eight elements of $E$, cancel equal terms with opposite signs.
If any term of $W$ remains, then the absolute value of the sum exceeds
$M$. Indeed, if $w$ is the largest remaining term of $W$, all copies
of $w$ have the same sign, and each smaller term is less than $w/10$.
The absolute value of the sum is therefore at least $w-7w/10>M$.
In particular, no nontrivial solution of \eqref{equality} in $E$
involves a member of $W$.

We shall choose $Y\subseteq V$ in Step~4 by means of
Lemma~\ref{select}. We first list the equations of the forms
\eqref{forbidden} that $Y$ must avoid. Whenever we exclude
$x+y=c$, we must ensure that $c\in2E$, so that we can still
represent $c$ without using $Y$. We refer to terms in $E$ as
fixed and to terms in $Y$ as variables.
First exclude the equations $x=w$ for $w\in W$. Since
$E_0\cap V=\varnothing$, this ensures that $E\cap Y=\varnothing$.
Put $V_0=(E\cup Y)\sm D$. Claim~1 preserves the solutions
involving $H$. Claims~2 and~3 deal in turn with the two cases
of \eqref{exception}.

\medskip
\noindent\textit{Claim 1.} \textit{By excluding equations of the forms
$x=c$ and $x+y=c$, we may ensure that every nontrivial solution
of \eqref{equality} in $E\cup Y$ involving an element of $H$ lies
in $P$. For each equation $x+y=c$ so excluded we have $c\in2E$.}

Consider a nontrivial solution
\begin{equation}\label{protected}
         h+x=f+g,\qquad h\in H,\quad x,f,g\in E\cup Y.
\end{equation}
If all terms lie in $E$, the assertion follows from Step~1 and
the observation above. Suppose that at least one term lies in $Y$.
By Step~2 we need consider only solutions with a term in $W$.
If a variable occurs on each side of \eqref{protected}, the other
term on the right is
congruent to $h$ modulo $q$ and hence equals $h$, a contradiction.
Thus either there is just one variable, whose value is determined
by the fixed terms, or $f,g\in Y$ and $f+g=h+x$ with $x\in E$.
In the latter case $h+x\in2E$. In both cases the constant has absolute
value greater than $M$, since a term of $W$ remains after cancellation.
This proves Claim~1.

\medskip
\noindent\textit{Claim 2.} \textit{For each $x\in E\cup Y$ we can choose
$a(x)\in D$ and $y(x)\in W$ such that}
\[
                  a(x)+x+y(x)\equiv b\pmod q.
\]
\textit{By excluding further equations of the forms $z=c$ and
$z_1-z_2=c$, we may ensure that}
\begin{equation}\label{I}
          a(x)+x+y(x)\notin3V_0\qquad(x\in E\cup Y).
\end{equation}

\begin{samepage}
For each $x\in E$ choose $a(x)\in D$ so that
\begin{equation}\label{choosea}
 \begin{gathered}
   a(x)+x\ \text{has a unique representation in }2E
                         \text{ up to order},\\
                     (b-a(x)-x)\bmod q\notin P .
 \end{gathered}
\end{equation}
If $x\in P$, the second condition is automatic. Indeed,
$-2X<b-a-x<0$ for every $a\in D$, and $q>3X$. The first condition
rules out at most one choice by Lemma~\ref{separate}(i), since
$D$ is separated in $A_0$ and every nontrivial solution in $E$
involving a member of $H$ lies in $P$.

If $x\in E\sm P$, the first condition is automatic, since a
nontrivial solution involving $a\in D$ cannot contain $x$. Failure of the second condition would give
$a+p\equiv b-x\pmod q$ for some $p\in P$. Since $2\le a+p\le2X<q$,
all such sums $a+p$ are equal as integers. By Lemma~\ref{separate}(ii)
applied to $A_0$, at most two choices of $a$ are excluded. This
proves that we can choose $a(x)$ as in \eqref{choosea}.
\par\end{samepage}

For $x\in Y$ take $a(x)=b$. Then $b-a(x)-x\equiv0\pmod q$ and
$0\notin P$. For every $x\in E\cup Y$ we can now take $y(x)\in W$
in the class $b-a(x)-x$ modulo $q$, using the same representative
of $0$ for all $x\in Y$. Moreover, we have
\[
 \begin{gathered}
 f+g=a(x)+x,\quad f,g\in E\cup Y\\
 \Longrightarrow\quad (f,g)\in\{(a(x),x),(x,a(x))\}.
 \end{gathered}
\]
Indeed, any other representation would give a nontrivial solution
involving $a(x)\in H$. By Claim~1 this forces $x,f,g\in P$.
In particular $x\in E$, and the two representations contradict
the first condition in \eqref{choosea}.

Suppose that $a(x)+x+y(x)=r_1+r_2+r_3$ with $r_i\in V_0$.
At most one of the $r_i$ belongs to $Y$. Otherwise, as every
element of $Y$ is divisible by $q$, the third term would be
congruent to $b$ modulo $q$. This is impossible, since $b$ is the
only element of $E\cup Y$ in that class and $b\notin V_0$. If some $r_i=y(x)$,
cancellation gives a representation of $a(x)+x$ without $a(x)$,
contrary to the uniqueness just proved. Thus $y(x)\in W$ remains
after cancellation. If all terms are fixed, the equality is impossible.
If there is just one variable, we exclude its value. If there are two,
one is $x$ and the other is on the right, so we exclude their
difference. In either case the constant has absolute value greater
than $M$. This proves Claim~2.

\medskip
\noindent\textit{Claim 3.} \textit{For each residue $j$ modulo $q$
we can choose distinct $u_j,v_j\in W$ with $u_j+v_j\equiv j\pmod q$
and exclude finitely many further equations of the form $z=c$
so that the following holds. If $c_1,c_2,r_1,r_2,r_3\in V_0$ satisfy}
\begin{equation}\label{II}
 \begin{gathered}
 c_1+c_2\equiv b\pmod q,\\
 c_1+c_2+u_j+v_j=e_j+r_1+r_2+r_3,
 \end{gathered}
\end{equation}
\textit{then both $u_j$ and $v_j$ occur among $r_1,r_2,r_3$.}

Choose $i$ outside $P\cup((j-P)\bmod q)$, which is possible since
$q>2|P|$. Take distinct $u_j,v_j\in W$ in the classes $i,j-i$
modulo $q$, respectively. This is possible even if the two classes
coincide.

Suppose that \eqref{II} holds. Neither $c_1$ nor $c_2$ belongs to $Y$,
since otherwise the other would equal $b$. As $r_1+r_2+r_3\equiv b\pmod q$, at most one of the $r_i$ belongs to $Y$, as in Claim~2.
If either $u_j$ or $v_j$ is missing from $r_1,r_2,r_3$, at least
one term of $W$ remains after cancellation, since $e_j\in E_0$.
The equality in \eqref{II} has eight terms. It is therefore
impossible if all terms are fixed, and otherwise determines a single
value of absolute value greater than $M$ to be excluded. This
proves Claim~3.

\stepname{4. Construction of the finite set $O$}
It remains to check that the number of equations specified above
is bounded independently of $M$. Put $r=|E_0|+2(q-|P|)=|E|$.
The number of equations is at most
\[
 K=r+|H|(r+1)^3+(r+1)^4+qr^2(r+1)^3.
\]
Indeed, we first exclude the elements of $W$. In Claim~1, for each
$h\in H$ there are at most $(r+1)^3$ choices, since each of $x,f,g$
is either one of the $r$ fixed terms or a variable. In Claim~2 there
are four positions $x,r_1,r_2,r_3$ to consider, since $a(x)$ and
$y(x)$ are fixed once $x\in E$ is specified or $x$ is declared to
be a variable. In Claim~3 there are $q$ choices for $j$, at most
$r^2$ choices for $c_1,c_2$ and at most $(r+1)^3$ choices for the
three remaining positions. Each choice gives at most one equation.
The case of two equal variables is included in Lemma~\ref{select}.

Since $K$ is independent of $M$ and all constants have absolute
value greater than $M$, we may take $M$ sufficiently large at the
outset. Apply Lemma~\ref{select} to $V$ with $m=q$, using the
remark following that lemma with $s=|H|$. Let $Y$ be the resulting
set.

Since $\sqrt M>10U$, the set $Y$ contains $V\cap[1,4U]$.
By \eqref{bridge}, $3(E\cup Y)$ contains $[3,4U]$.
For $g>4U$ take $j=g\bmod q$. Then $g-e_j>3.9U$ is a multiple
of $q$. By Lemma~\ref{select}, it has a representation as in
\eqref{balanced} with $x,y\in Y$, unless $x+y=g-e_j$ is one of
the excluded equations. In that case $g-e_j\in2E$ by Claim~1.

Choose an integer $C>100\max\{U,\max E\}$ and put
$O=(E\cup Y)\cap[1,C]$. We have
\begin{equation}\label{Ccover}
                [3,1.4C]\subseteq3O .
\end{equation}
Indeed, for $g\le4U$ all terms in \eqref{bridge} have been retained.
For $4U<g\le1.4C$ the two summands from $Y$, when used, are at most
$0.6(g-e_j)\le0.84C$, and $E\subseteq O$. Every element of $O$
greater than $C/100$ is a multiple of $q$, and each $p\in P$ is
the only element of $O$ in its class modulo $q$.

Put $O'=O\sm D$. Since $E\subseteq O$, all the chosen elements
$y(x),u_j,v_j$ belong to $O$. As $O'\subseteq V_0$, \eqref{I} gives
$a(x)+x+y(x)\notin3O'$ for every $x\in O$.
For $c_1,c_2\in O'$ with $c_1+c_2\equiv b\pmod q$, Claim~3 gives
\begin{equation}\label{trunc}
 c_1+c_2+u_j+v_j-e_j\in3O'
       \quad\Longrightarrow\quad c_1+c_2-e_j\in O'.
\end{equation}
In fact, in any representation on the left by three elements of $O'$,
two of the summands must be $u_j$ and $v_j$. The third is therefore
$c_1+c_2-e_j$ and belongs to $O'$ itself.

\stepname{5. Choice of $n$ and proof of \eqref{goal}}
With $O$ fixed, choose $n\equiv b\pmod q$ sufficiently large.
Apply Lemma~\ref{select} with $m=q$, with $C$ in place of $U$ and
with the set of all multiples of $q$ greater than $1.1C$. We exclude
the equations
\[
         x=c\quad(c\in n-3O'),\qquad x+y=c\quad(c\in n-2O').
\]
There are at most $|O|^3+|O|^2$ such equations, and every constant
is at least $n-3C$. We therefore apply the lemma with parameter $M_Z=n-3C$, taking
$n$ so large that $n>10C$ and $\sqrt{M_Z}>5C$. The resulting set
$Z$ contains every multiple of $q$ in $(1.1C,5C]$. Since there is
no restriction on differences, we may also assume that $Z$ contains
all sufficiently large multiples of $q$.

We have $n\notin4(O'\cup Z)$. Indeed, $n>4C$ and the excluded
equations rule out representations with one or two terms in $Z$.
If three terms belonged to $Z$, the fourth would have to equal $b$,
and if all four belonged to $Z$, then $q\mid n$. Both are impossible.

We now add the two families of integers indicated at the beginning
of the proof. For $x\in O$, put
\begin{equation}\label{adjoinI}
                   z_x=n-a(x)-x-y(x).
\end{equation}
For $0\le j<q$ and $c_1,c_2\in O'$ satisfying
$c_1+c_2\equiv b\pmod q$ and $c_1+c_2-e_j\notin O'$, put
\begin{equation}\label{adjoinII}
                z_{j,c_1,c_2}=n+e_j-c_1-c_2-u_j-v_j.
\end{equation}
Let $A'$ be obtained from $O\cup Z$ by adjoining all the integers
in \eqref{adjoinI} and \eqref{adjoinII}. By Claims~2 and~3 each of
these integers is a multiple of $q$ and is at least $n-4C>1.1C$.

Suppose that $n\in4(A'\sm D)$. At least one summand must be an
integer $z$ of the form \eqref{adjoinI} or \eqref{adjoinII}.
In the first case
\[
        n-z=a(x)+x+y(x)<C+2C/100,
\]
since $x\le C$ and $a(x),y(x)\in E$. In the second case $c_1,c_2$
belong to $E$, as observed in the proof of Claim~3. Hence
\[
        n-z=c_1+c_2+u_j+v_j-e_j<4C/100.
\]
In either case $n-z<1.1C$, so the other three summands belong to
$O'$. This contradicts Claim~2 in the first case. In the second
case \eqref{trunc} gives $c_1+c_2-e_j\in O'$, contrary to the
choice of $c_1,c_2$ in \eqref{adjoinII}. This proves \eqref{goal}.

\stepname{6. Verification that $(A',q,P)$ is admissible}
First we show that $3A'=[3,\infty)$. For $3\le g\le1.4C$
use \eqref{Ccover}. For $1.4C<g\le4C$ take $j=g\bmod q$ and a
multiple $w$ of $q$ in $[3U,4U]$. By the choice of $Y$ in Step~4, every such
multiple belongs to $O$.
Then $g-e_j-w$ is a multiple of $q$ and
\[
       1.1C<1.4C-U/100-4U<g-e_j-w\le4C.
\]
Hence $g-e_j-w\in Z$. For $g>4C$, take $j=g\bmod q$ again.
Since $g-e_j>3.9C$, Lemma~\ref{select} gives $g-e_j\in2Z$
unless $g-e_j\in n-2O'$. In the latter case
\[
       g=n+e_j-c_1-c_2,\qquad c_1,c_2\in O',\quad
                                      c_1+c_2\equiv b\pmod q .
\]
Here the congruence follows from $q\mid(g-e_j)$. If
$x=c_1+c_2-e_j\in O'$, then
\[
             g=n-x=a(x)+y(x)+z_x
\]
by \eqref{adjoinI}. If $c_1+c_2-e_j\notin O'$, then
\[
             g=u_j+v_j+z_{j,c_1,c_2}
\]
by \eqref{adjoinII}. Hence $3A'=[3,\infty)$.

Finally, we show that every nontrivial solution $p+x=f+g$ in $A'$
with $p\in P$ lies in $O$. All elements of $A'\sm O$ are multiples
of $q$ greater than $1.1C$. If both sides contain such an element,
the other term on the right must be $p$ by reduction modulo $q$,
contrary to nontriviality.
If only the right side contains such an element, then
$p+x\le1.01C< f+g$. It remains to consider $x\in A'\sm O$ and
$f,g\in O$. In this case both $f$ and $g$ exceed $C/100$, since
otherwise $f+g\le1.01C$. Thus $q$ divides $f,g$ and $x$, which
contradicts $0<p<q$.

Consequently only finitely many nontrivial solutions involve an
element of $P$, and those involving an element of $H$ are unchanged
by Claim~1 and Step~1. Also, $A'\cap[1,X]=P$ and $q>1000(|P|+1)$.
Each $p\in P$ is the unique element of $A'$ in its nonzero
residue class modulo $q$.
The set $A'$ contains all the representatives $e_j$ and, from some
point on, consists of all multiples of $q$. Hence $(A',q,P)$ is
admissible. This completes the proof of Lemma~\ref{step}.\hfill$\square$

\section{Proof of Theorem~\ref{main}}\label{final}

We first prove the theorem for $k=3$.
For $S$ as in Lemma~\ref{base}, let
\[
                    A=\{s-1:s\in S,\ s\ge2\}.
\]
Since $1,2\in S$, we have $1\in A$ and $S_A=S$. By
Lemma~\ref{trans} with $D=\varnothing$, the assertions
$3S=[3,\infty)$ and $|\N\sm2S|=\infty$ give
\[
               \sig{3}(A)=\N,\qquad |\N\sm\sig{2}(A)|=\infty.
\]
Let $B$ be an infinite subset of $A$. Applying Lemma~\ref{base}
to $B+1\subseteq S$, we obtain a three-element set $D\subseteq B$
such that $4(S\sm(D+1))$ omits infinitely many integers. By
\eqref{translation}, each such integer $n>4$ gives
$n-4\notin\sig{4}(A\sm D)$. This proves the theorem for $A_3=A$.

Now let $k\ge4$. Put $m=k-2$ and let
\[
                         A_k=\{1\}\cup (m\cdot A).
\]
For any $n\in\N$, write $n=mq+r$ with $0\le r<m$. If $q=0$,
then $n$ is a sum of $n$ ones and $n<m$. If $q\ge1$, then
$q=a_1+\cdots+a_s$ with $a_i\in A$ and $1\le s\le3$. Hence
\[
       n=ma_1+\cdots+ma_s+\underbrace{1+\cdots+1}_{r},
       \qquad s+r\le 3+m-1=k.
\]
It follows that $\sig{k}(A_k)=\N$.

We give the general form of the dilation argument used in the
Introduction. A sum of elements of $A_k$ congruent to $-1$ modulo
$m$ must contain at least $m-1$ ones. More precisely, for every
$C\subseteq\N$ with $1\in C$ and all $u,j\in\N$ we have
\begin{equation}\label{lift}
 mu+m-1\in\Sigma_{\le m-1+j}\bigl(\{1\}\cup(m\cdot C)\bigr)
 \quad\Longleftrightarrow\quad u\in\Sigma_{\le j}(C).
\end{equation}
To prove the reverse implication, multiply each summand in a
representation of $u$ by $m$ and adjoin $m-1$ ones. Conversely, write
\[
 mu+m-1=m(c_1+\cdots+c_s)+t,\qquad s+t\le m-1+j,
\]
where $c_i\in C$ and $s,t\ge0$, allowing an empty sum. Reduction
modulo $m$ gives $t=m-1+\ell m$ for some integer $\ell\ge0$.
Consequently
\[
 u=c_1+\cdots+c_s+\ell,\qquad
       1\le s+\ell\le j-(m-1)\ell\le j.
\]
Since $1\in C$, the last term $\ell$ may be replaced by $\ell$
copies of $1$. This proves \eqref{lift}.

Taking $C=A$ and $j=2$ in \eqref{lift}, we deduce from
$|\N\sm\sig{2}(A)|=\infty$ that
\[
            |\N\sm\sig{k-1}(A_k)|=\infty .
\]
Let $B$ be any infinite subset of $A_k$. Then
\[
             B_0=\{a\in A:ma\in B\}\sm\{1\}
\]
is infinite. By the case $k=3$, there exists $D_0\subseteq B_0$
with $|D_0|=3$ such that $\N\sm\sig{4}(A\sm D_0)$ is infinite.
Put $D=m\cdot D_0$. Clearly, $D\subseteq B$, $|D|=3$ and
\[
        A_k\sm D=\{1\}\cup\bigl(m\cdot(A\sm D_0)\bigr).
\]
As $1\in A\sm D_0$, taking $C=A\sm D_0$ and $j=4$ in \eqref{lift}
gives
\[
 \{mu+m-1:u\in\N\sm\sig{4}(A\sm D_0)\}
                  \subseteq\N\sm\sig{k+1}(A_k\sm D).
\]
This completes the proof of Theorem~\ref{main}.\hfill$\square$

\begin{remark}
The same conclusion holds for sums of exactly $k$ terms. Indeed,
put $S=\{1\}\cup(A_k+1)$. Since $1\in S$, we have $k\in kS$.
By \eqref{translation}, $kS=[k,\infty)$ and $(k-1)S$ omits
infinitely many positive integers. Given an infinite $B\subseteq S$,
apply Theorem~\ref{main} to $\{b-1:b\in B,\ b>1\}\subseteq A_k$.
For the resulting three-element set $D$ we have $D+1\subseteq B$,
and \eqref{translation} shows that $(k+1)(S\sm(D+1))$ misses
infinitely many positive integers.
\end{remark}

\section*{Declaration of generative AI and AI-assisted technologies in the manuscript preparation process}
The author used ChatGPT (OpenAI) to develop and check the proof,
to search the literature and to draft and revise the manuscript.
Its use in the proof included the choice of the three elements
of $D$ and the construction of the exceptional representations
in Section~\ref{technical}. The author takes responsibility for
the content of the manuscript.

\end{document}